\documentclass{article}%
\usepackage{graphicx}
\usepackage{amsmath,amssymb,amsfonts}%
\usepackage{theorem}%
\usepackage{color}%
\usepackage[hidelinks]{hyperref}
\usepackage[font={small, it}]{caption}
\usepackage{MnSymbol}
\usepackage{subcaption}
\usepackage{tikz}
\usepackage{makeidx}

\theoremstyle{change}%
\newtheorem{definition}{Definition:}[section]%
\newtheorem{proposition}[definition]{Proposition:}%
\newtheorem{theorem}[definition]{Theorem:}%
\newtheorem{lemma}[definition]{Lemma:}%
{\theorembodyfont{\rmfamily}\newtheorem{remark}[definition]{Remark:}}%
{\theorembodyfont{\rmfamily}}%

\newenvironment{proof}
{{\bf Proof:}}
{\qquad \hspace*{\fill} $\Box$}%

\newcommand{\fg}{\mathfrak{g}}%
\newcommand{\fr}{\mathfrak{r}}%
\newcommand{\fn}{\mathfrak{n}}%
\newcommand{\fh}{\mathfrak{h}}%
\newcommand{\fl}{\mathfrak{l}}%
\newcommand{\ad}{\operatorname{ad}}%
\newcommand{\id}{\operatorname{id}}
\newcommand{\inner}{\operatorname{int}}%
\newcommand{\fix}{\operatorname{fix}}%
\newcommand{\rme}{\mathrm{e}}%
\newcommand{\EC}{\mathcal{E}}%
\newcommand{\HC}{\mathcal{H}}%
\newcommand{\OC}{\mathcal{O}}%
\newcommand{\NC}{\mathcal{N}}%
\newcommand{\RC}{\mathcal{R}}%
\newcommand{\UC}{\mathcal{U}}%
\newcommand{\AC}{\mathcal{A}}%
\newcommand{\XC}{\mathcal{X}}%
\newcommand{\DC}{\mathcal{D}}%
\newcommand{\N}{\mathbb{N}}%
\newcommand{\R}{\mathbb{R}}%

\begin{document}

	\title{Open Reachable Sets and Control Sets for Linear Control Systems on Lie Groups}%
	\author{Adriano Da Silva\footnote{e-mail: adasilva@academicos.uta.cl}\\Departamento de Matem{\'a}tica,\\Universidad
de Tarapac{\'a}, Arica, Chile}

	\date{\today }
	\maketitle

\begin{abstract}
We study reachable sets and control sets of linear control systems on connected Lie groups. The main hypothesis is that the positive reachable set is open for at least one initial state. This is weaker than the assumptions used in earlier controllability results, which require an openness condition at the identity. Assuming that the identity component $G^0_1$ of the central dynamical subgroup has finite semisimple center, we prove that
\[
 xG^{+,0}_1\subset\mathcal{O}^+(x),
 \qquad
 xG^{-,0}_1\subset\mathcal{O}^-(x)
\]
whenever $\mathcal{O}^+(x)$ is open. We then derive structural properties of control sets, including uniqueness for decomposable groups and descriptions of their domains of attraction and repulsion.
\end{abstract}

	

\section{Introduction}

Linear control systems on Lie groups provide a natural extension of classical linear control systems from Euclidean spaces to state spaces with a nontrivial group structure. They take the form of control-affine systems whose drift is a linear vector field and whose controlled vector fields are right-invariant. The flow of the drift consists of Lie-group automorphisms, so the algebraic structure of the group interacts directly with the system's dynamics. This framework is also relevant beyond Lie groups themselves: under suitable completeness and finite-dimensionality assumptions, transitive control-affine systems on connected manifolds can be represented, up to equivalence, as linear control systems on Lie groups or homogeneous spaces; see \cite{Tirao,JPh1}.

A central theme in the study of these systems is the relationship between controllability and the algebraic data associated with the drift. In particular, the derivation corresponding to the linear vector field has a Jordan decomposition that determines the unstable, central, and stable dynamical subgroups. These subgroups play a key role in describing reachable sets and the topological properties of control sets. Controllability criteria based on the spectrum of the derivation have been established for solvable Lie groups and for Lie groups with finite semisimple center in \cite{DS,ADS}. Further work has investigated the structure of control sets for decomposable and semisimple Lie groups, examples on low-dimensional solvable groups, central periodic points, and chain control sets \cite{CentralPeriodic,AyalaDaSilvaSemisimple,DSAyGZ, DaSilvaGramaRobles,DS2}. More recently, weak existence criteria for control sets with nonempty interior have been obtained for solvable and nilpotent Lie groups \cite{DaSilvaSolvable,DaSilvaRojasNilpotent}.

 In \cite{DS}, controllability criteria for solvable Lie groups are obtained under the assumption that the positive reachable set from the identity is open, together with a spectral condition on the derivation. In \cite{ADS}, a related criterion for connected Lie groups with finite center assumes that the identity belongs to the interior of a reachable set at some fixed positive time. The novelty of the present work is that we do not require openness at the identity, or at any other prescribed point. Instead, we assume only that the positive reachable set \(\mathcal{O}^+(x)\) is open for at least one point \(x\in G\), which may be arbitrary. Thus, the openness hypothesis is not tied to the identity element, as in the aforementioned works, but is required to hold somewhere on the group. This shift in the base point is the precise distinction between our hypothesis and those previously considered in \cite{DS} and \cite{ADS}. In particular, this condition is also equivalent to the existence of a control set with nonempty interior.
Let \(G^+\), \(G^0\), and \(G^-\) denote the dynamical subgroups associated with the positive, central, and negative parts of the Jordan decomposition of the derivation of the linear vector field. Our main result shows that, if the identity component \(G^0_1\) of the central dynamical subgroup has finite semisimple center and \(\mathcal{O}^+(x)\) is open, then
\[
 xG^{+,0}_1\subset \mathcal{O}^+(x),
 \qquad
 xG^{-,0}_1\subset \mathcal{O}^-(x).
\]
These inclusions yield information about the structure of control sets with nonempty interior. In particular, assuming such a control set exists, we prove its uniqueness when the group is decomposable, describe its domains of attraction and repulsion in terms of \(G^-\) and \(G^+\), respectively, and characterize the existence of a unique bounded control set with nonempty interior through compactness of the central dynamical subgroup.

The paper is organized as follows. Section~2 recalls the necessary background on linear vector fields and their derivations, dynamical subgroups, and linear control systems on Lie groups. Section~3 studies reachable sets and proves the main inclusion theorem under the stated openness hypothesis. Section~4 applies this result to the structure and topological properties of control sets with nonempty interior. Section~5 summarizes the conclusions and discusses directions for future research, particularly the search for weak conditions that guarantee the existence of such control sets.

\subsection*{Notations}

If $H \subset G$ is a subgroup, we denote by $H_1$ the connected component of $H$ containing the identity element $e \in G$. 
For each $g \in G$, we denote by $L_g$ and $R_g$ the left and right translations by $g$, respectively. If $f : G \to H$ is a differentiable map between Lie groups, the differential of $f$ at $x \in G$ is denoted by $(df)_x$. If $\varphi:\R\times G\rightarrow G$ is a flow on $G$, we say that a subset $A\subset G$ is $\varphi$-positively (negatively), invariant, if $$\varphi_t(A)\subset A,\hspace{.5cm} \forall t>0 \hspace{.5cm}(\varphi_t(A)\subset A, \hspace{.5cm}\forall t<0).$$
The subset $A$ is said to be $\varphi$-invariant if it is $\varphi$-positively and negatively invariant

\section{Preliminaries}

This section recalls the main facts about linear vector fields and linear control systems needed in the sequel. 

\subsection{Linear vector fields and their derivations}

Let $G$ be a connected Lie group with Lie algebra $\mathfrak{g}$, identified with the space of right-invariant vector fields on $G$. A vector field $\mathcal{X}$ on $G$ is called {\bf linear} if, for every $Y \in \mathfrak{g}$, 
\[
[\mathcal{X}, Y] \in \mathfrak{g} \quad \text{and} \quad \mathcal{X}(e) = 0.
\]
Following \cite[Theorem 1]{JPh1}, a linear vector field $\mathcal{X}$ is complete, and its associated flow $\{\varphi_t\}_{t \in \mathbb{R}}$ is a one-parameter subgroup of $\mathrm{Aut}(G)$ satisfying
\begin{equation}
\label{derivativeonorigin} 
(d\varphi_{t})_{e} = \mathrm{e}^{t\mathcal{D}} \quad \text{and} \quad \varphi_t(\exp X) = \exp(\mathrm{e}^{t\mathcal{D}}X), \quad \forall t \in \mathbb{R},\; X \in \mathfrak{g},
\end{equation}
where $\mathcal{D}:\mathfrak{g} \rightarrow \mathfrak{g}$ is the derivation defined by $\mathcal{D}(Y):=-[\mathcal{X},Y]$, and $\mathrm{e}^{t\mathcal{D}}$ denotes its exponential.

A derivation $\mathcal{D}$ of $\mathfrak{g}$ is said to be {\bf nilpotent} if $\mathcal{D}^n \equiv 0$ for some $n \in \mathbb{N}$. It is {\bf elliptic} (resp. {\bf hyperbolic}) if it is semisimple and all of its eigenvalues are purely imaginary (resp. real). The {\bf (additive) Jordan decomposition} of $\mathcal{D}$ is given by
\[
\mathcal{D} = \mathcal{D}^{\mathrm{H}} + \mathcal{D}^{\mathrm{E}} + \mathcal{D}^{\mathrm{N}}, \quad \text{where} \quad \mathcal{D},\; \mathcal{D}^{\mathrm{H}},\; \mathcal{D}^{\mathrm{E}},\; \text{and } \mathcal{D}^{\mathrm{N}} \text{ commute,}
\]
and $\mathcal{D}^{\mathrm{H}}$ is hyperbolic, $\mathcal{D}^{\mathrm{E}}$ is elliptic, and $\mathcal{D}^{\mathrm{N}}$ is nilpotent. Moreover, each component is itself a derivation.

By the correspondence between linear vector fields and derivations, a linear vector field $\mathcal{X}$ is called {\bf hyperbolic}, {\bf elliptic}, or {\bf nilpotent} when its associated derivation $\mathcal{D}$ is of the corresponding type. According to results in \cite{DSAyPH}, the Jordan decomposition of $\mathcal{D}$ induces a commutative decomposition $\mathcal{X} = \mathcal{X}_{\mathrm{H}} + \mathcal{X}_{\mathrm{E}} + \mathcal{X}_{\mathrm{N}}$ into linear vector fields whose associated derivations are $\mathcal{D}^{\mathrm{H}}$, $\mathcal{D}^{\mathrm{E}}$, and $\mathcal{D}^{\mathrm{N}}$, respectively. This is also referred to as the Jordan decomposition of $\mathcal{X}$.

\subsection{The dynamical subgroups}

Consider a linear vector field $\mathcal{X}$ on a connected Lie group $G$ with Jordan decomposition
$$\mathcal{X}=\mathcal{X}_{\mathrm{E}}+\mathcal{X}_{\mathrm{H}}+\mathcal{X}_{\mathrm{N}}.$$
Let $\XC_{\HC}$ denote the hyperbolic part of $\XC$, and let $\DC_{\mathrm{H}}$ be its associated derivation. Define
$$\mathfrak{g}^+=\bigoplus_{\lambda>0}\mathfrak{g}_{\lambda}, \hspace{.5cm}\mathfrak{g}^-=\bigoplus_{\lambda<0}\mathfrak{g}_{\lambda}, \hspace{.5cm}\mbox{ and }\hspace{.5cm}\mathfrak{g}^0=\ker\DC_H,$$
where $\mathfrak{g}_{\lambda}=\{X\in\fg; \DC_{\HC}X=\lambda X\}.$ Since $\DC_{\HC}$ is diagonalizable and has only real eigenvalues, 
$$\fg=\fg^+\oplus\fg^0\oplus\fg^-.$$

The standard properties of the Jordan decomposition of derivations (see, for example, \cite{DSAyPH}) imply that $\fg^+$, $\fg^0$, and $\fg^-$ are Lie subalgebras, and that $\fg^+$ and $\fg^-$ are nilpotent.

In particular, 
$$G^{\pm}=\mathrm{exp}(\fg^{\pm})\hspace{.5cm}\mbox{ and }\hspace{.5cm}G^0=\fix(\varphi^{\mathrm{H}}),$$
are Lie subgroups with Lie algebras $\fg^{\pm}$ and $\fg^0$, respectively.

\begin{definition}
    With this notation, the subgroups $G^+, G^-$ and $G^0$ are called the dynamical subgroups associated with $\mathcal{X}$ (or with $\varphi$).
\end{definition}

The following proposition summarizes the principal properties of the dynamical subgroups. For the proof see \cite[Proposition 2.9]{DS}.

\begin{proposition}
\label{dynamical}
The following properties hold:
\begin{enumerate}
\item $G^+, G^-$ and $G^0$ are invariant under $\varphi_t$ and its Jordan components;
    \item $G^-$ and $G^+$ are connected, simply connected, $\varphi$-invariant Lie subgroups; 
    \item $G^0$ normalizes $G^+$ and $G^-$, and consequently $G^{+,0} := G^+G^0$ and $G^{-,0} := G^-G^0$ are subgroups of $G$;
    \item $G^- \cap G^0 = G^+ \cap G^0 = G^{-,0} \cap G^+ = G^{+,0} \cap G^- = \{e\}$. Consequently, all the subgroups 
    $$G^+, G^0, G^-, G^{+, 0} \mbox{ and }G^{-, 0} \mbox{ are closed subgroups of }G;$$
    \item The set $G^+G^0G^-$ is an open submanifold of $G$, diffeomorphic to $G^+\times G^0\times G^-$.
\end{enumerate}
\end{proposition}

As we shall see below, the open neighborhoods $G^{+,0}G^-$ and $G^{-,0}G^+$ of the identity encode important information about the dynamics of the flow of $\mathcal{X}$ and of the associated linear control system. We next introduce the notion of decomposability, which will be useful in what follows.

\begin{definition}
    Let $G$ be a connected Lie group and let $\mathcal{X}$ be a linear vector field. We say that $\mathcal{X}$ (or its flow $\varphi$) decomposes $G$ if, as a manifold, 
    $$G=G^+G^0G^-=G^-G^0G^+,$$
    where $G^+$, $G^0$, and $G^-$ are the dynamical subgroups associated with $\mathcal{X}$. In this case, every element $g\in G$ has a unique decomposition into factors from $G^+$, $G^0$, and $G^-$.
\end{definition}

    As shown in \cite[Proposition 2.9]{DS}, solvable Lie groups are decomposable; see also \cite[Proposition 3.3]{DSAyGZ}. Moreover, $G$ is decomposable whenever the central dynamical subgroup $G^0$ is compact. These criteria illustrate how the nilradical and the central dynamical subgroup influence decomposability.

\subsection{Control-affine systems}

We now define linear control systems on Lie groups, which generalize their Euclidean counterparts; see \cite{Tirao}. Their relevance is also reflected in the equivalence theorem of \cite[Theorem 5]{JPh1}: every transitive control-affine system on a connected manifold whose vector fields generate a finite-dimensional Lie algebra is equivalent to a linear control system on a Lie group or a homogeneous space.

 Let $G$ be a connected Lie group with Lie algebra $\fg$, which we identify with the space of right-invariant vector fields. A {\bf linear control system (LCS)} on $G$ is defined by the following family of ordinary differential equations:
 \begin{flalign*}
&&\dot{g}(t)=\mathcal{X}(g)+\sum_{j=1}^m u_j Y_j(g), \hspace{.5cm} u=(u_1, \ldots, u_m)\in\UC, 
&&\hspace{-1cm}(\Sigma_G)
\end{flalign*}
where $\XC$ is a linear vector field, $Y_1, \ldots, Y_m$ are right-invariant vector fields, and $\mathcal{U}$ denotes the set of admissible \textbf{control functions}, defined by
\[
\mathcal{U} := \{ u : \mathbb{R} \to \mathbb{R}^m, \text{ locally integrable with } u(t) \in \Omega \text{ for all } t \in \mathbb{R} \}.
\]
Under our assumptions on the control range $\Omega$, the control space $\mathcal{U}$ is compact, path-connected, and metrizable in the weak-* topology of $L^\infty(\mathbb{R},\mathbb{R}^m)=(L^1(\mathbb{R},\mathbb{R}^m))^*$; see \cite[Proposition 1.14]{Ka2}.

 For every $g\in G$ and $u\in\UC$, the solution of $\Sigma_G$ is defined for all $t\in\R$ and determines an absolutely continuous map $\phi:\R\times G\times\UC\to G$ satisfying
\[
\phi_{t, u} \circ R_g = R_{\varphi_t(g)} \circ \phi_{t, u},
\]
where, for brevity, we write $\phi_{S, u}(g) := \phi(S, g, u)$. 

For each $g\in G$, define
\[
\mathcal{O}_{\tau}^+(g) := \left\{ \phi(\tau,g, u) : u \in \mathcal{U} \right\},
\]
\[
\mathcal{O}_{\leq \tau}^+(g) := \bigcup_{t \in [0, \tau]} \mathcal{O}_t^+(g) \quad \text{and} \quad \mathcal{O}^+(g) := \bigcup_{\tau > 0} \mathcal{O}_{\tau}^+(g),
\]
These sets are, respectively, the set of points \textbf{reachable from $g$ at time $\tau>0$}, the set of points \textbf{reachable from $g$ in time at most $\tau$}, and the \textbf{positive reachable set from $g$}. Similarly, $\mathcal{O}^-_\tau(g)$, $\mathcal{O}^-_{\leq\tau}(g)$, and $\mathcal{O}^-(g)$ denote the sets of points from which $g$ can be reached in time $\tau$, in time at most $\tau$, and in arbitrary positive time, respectively.

The following proposition records basic composition properties of the reachable sets of a linear control system. Its proof can be found in \cite[Proposition 2]{Jouan}.

\begin{proposition}
    The following properties hold:
\begin{enumerate}
    \item For any $\tau>0$ it holds $\mathcal{O}^+_{\leq\tau}(e)=\mathcal{O}^+_{\tau}(e)$;
    \item For all $0<\tau_1\leq\tau_2$ it holds that $\mathcal{O}^+_{\tau_1}(e)\subset \mathcal{O}^+_{\tau_2}(e)$;
    \item For every $g\in G$ and $\tau>0$, $\OC^+_{\tau}(g)=\OC^+_{\tau}(e)\varphi_{\tau}(g)$;
    \item For all $\tau_1,\tau_2>0$, $\mathcal{O}^{+}_{\tau_1+\tau_2}(e)=\mathcal{O}^{+}_{\tau_1}(e)\varphi_{\tau_1}(\mathcal{O}^{+}_{\tau_2}(e))$.
    \end{enumerate}
    
\end{proposition}

The system $\Sigma_G$ is called \textbf{locally accessible} if, for every $g\in G$ and every $\tau>0$, the sets $\mathcal{O}^+_{\leq\tau}(g)$ and $\mathcal{O}^-_{\leq\tau}(g)$ have nonempty interiors. Since $\Sigma_G$ is real analytic, local accessibility is equivalent to the \textbf{Lie algebra rank condition (LARC)}:
$$\mathfrak{g}=\mathrm{span}_{\mathrm{Lie}}\{\mathcal{D}^kY_j, k\in \N, j=1, \ldots, m\},$$
where $\DC$ is the derivation associated with $\mathcal{X}$.

The system $\Sigma_G$ is said to be {\bf controllable} if, for one (and hence every) $g\in G$, 
$$G=\OC^+(g)\cap \OC^-(g).$$
A related, weaker notion is that of a control set.

\begin{definition}
\label{control}
    A control set of $\Sigma_G$ is a nonempty subset $D\subset G$ that is maximal with respect to inclusion and has the following properties:
    \begin{itemize}
        \item[(i)] {\it (Weak invariance)} For all $x\in D$, there exists $u\in\UC$ with $\phi(t, x, u)\in D$ for all $t>0$;
        \item[(ii)] {\it (Approximate controllability)} For any $x\in D$, it holds that $D\subset\overline{\OC^+(x)}$.
    \end{itemize}
\end{definition}

Control sets play a central role in the study of control-affine systems because they contain important dynamical objects, including equilibria, recurrent points, and periodic orbits; see \cite[Chapter 4]{FCWK}. In particular, the system is exactly controllable on the interior of every control set: 
\[
\forall x, y \in \operatorname{int}(D), \quad \exists S > 0, \, u \in \mathcal{U} \text{ such that } y = \phi(S, x, u).
\]

\begin{remark}
\label{interiorControl}
By \cite[Proposition 3.2.5]{FCWK}, every subset $D_0\subset G$ satisfying conditions (i) and (ii) in Definition~\ref{control} is contained in a control set. In particular, if $x\in\operatorname{int}\mathcal{O}^+(x)$, then $D_0=\operatorname{int}\mathcal{O}^+(x)\cap\operatorname{int}\mathcal{O}^-(x)$ is a nonempty open set satisfying these conditions. Therefore, there exists a control set $D_x$ such that $x\in\operatorname{int}(D_x)$.
\end{remark}

%Some properties of control sets:

\section{Reachable Sets of Linear Control Systems}

In this section, we study reachable sets of linear control systems. We prove that if $\mathcal{O}^+(x)$ is open, then it contains the coset $xG^{+,0}_1$, where $G^{+,0}_1$ is the identity component of $G^{+,0}$. This inclusion leads to further results on controllability in terms of the dynamical subgroups.

We begin with a lemma that gives a sufficient condition for the positive orbit to be invariant under right translations.

\begin{lemma}
\label{translation}
    Let $g, x\in G$. Then, 
    $$\forall t\leq 0, \hspace{.5cm}x\varphi_t(g)\in\OC^+(x)\hspace{.5cm}\implies\hspace{.5cm}\OC^+(x)g\subset \OC^+(x).$$
\end{lemma}

\begin{proof}
    To prove the claim, let $\tau_1>0$ and $u_1\in\UC$, and consider $\phi_{\tau_1,u_1}(x)g$. Since $x\varphi_{-\tau_1}(g)\in\OC^+(x)$, we obtain 
    $$\phi_{\tau_1, u_1}(x)g=\phi_{\tau_1, u_1}(x)\varphi_{\tau_1}(\varphi_{-\tau_1}(g))=\phi_{\tau_1, u_1}(x\varphi_{-\tau_1}(g))\in\phi_{\tau_1, u_1}\left(\mathcal{O}^{+}(x)\right)\subset\OC^+(x),$$
This completes the proof.
\end{proof}

\begin{remark}
    Under the hypothesis of the preceding lemma, the interior and the closure of $\OC^+(x)$ are also invariant under right translations, because right translations are diffeomorphisms. 
\end{remark}

The preceding lemma yields the following proposition:

\begin{proposition}
\label{invariance}
        Let $H\subset G$ be a connected, $\varphi$-invariant subgroup with Lie algebra $\fh$. Then:
        \begin{itemize}
            \item[(i)]If $U\subset H$ is a $\varphi$-negatively invariant neighborhood of the identity with $xU\subset xH\cap\OC^+(x)$, then $xH\subset \OC^+(x)$;

            \item[(ii)] If $x\exp Y\in \OC^+(x)$ for any $Y\in\fh$, then $xH\subset\OC^+(x)$;

            \item[(iii)] If $\fn$ is an ideal of $\fh$ such that $\DC(\fh)\subset\fn$ and $xH\cap\OC^+(x)$ is a neighborhood of $x\in xH$, then 
            $$xN\subset\OC^+(x)\hspace{.5cm}\implies\hspace{.5cm} xH\subset\OC^+(x),$$
            where $N:=\langle\exp\fn\rangle$ is the connected subgroup associated with $\fn$. 
        \end{itemize}
\end{proposition}

\begin{proof}
        (i) Since $H$ is connected, $H=\bigcup_{n\in\N}U^n$. It therefore suffices to show that $xU^n\subset\OC^+(x)$ for every $n\in\N$. The claim holds for $n=1$ by hypothesis. Suppose inductively that $xU^n\subset\OC^+(x)$. By the negative $\varphi$-invariance of $U$, we have $x\varphi_t(g)\in xU\subset\OC^+(x)$ for every $g\in U$ and every $t\in\R$. Hence, by Lemma \ref{translation}, it follows that
        $$xU^ng\subset \OC^+(x)g\subset\OC^+(x).$$
        Since $g\in U$ was arbitrary, it follows that $xU^{n+1}\subset\OC^+(x)$.
        
        (ii) Since $\fh$ is $\DC$-invariant, $\rme^{t\DC}Y\in\fh$ for every $t\in\R$ and $Y\in\fh$. Thus, by hypothesis, 
        $$x\varphi_t(\exp Y)=x\exp(\rme^{t\DC}Y)\in\OC^+(x).$$
        In particular, by Lemma \ref{translation}
        $$\forall Y\in\fh, \hspace{.5cm}\OC^+(x)\rme^Y\subset \OC^+(x).$$
        Since $H$ is connected, for any $g\in H$ there exists $Y_1, \ldots, Y_k\in\fh$ such that $g=\rme^{Y_1}\cdots\rme^{Y_k}$. Applying the preceding inclusion $k$ times gives 
        $$\OC^+(x)g=\OC^+(x)\rme^{Y_1}\cdots\rme^{Y_k}\subset \OC^+(x)\rme^{Y_2}\cdots\rme^{Y_k}$$
        $$\cdots\subset \OC^+(x)\rme^{Y_k}\subset \OC^+(x).$$

\bigskip

(iii) For $Y\in\fh$ and $t\in\R$, the hypothesis implies that
$$\rme^{t\DC}Y=Y+\sum_{j=1}^{+\infty}\frac{t^j}{j!}\DC^jY=Y+Z, \hspace{.5cm}\mbox{ where }\hspace{.5cm} Z=Z_{t, Y}:=\sum_{j=1}^{+\infty}\frac{t^j}{j!}\DC^jY.$$
Since $\fn$ is an ideal, $N$ is a normal subgroup and hence
$$\varphi_t(\rme^{Y})=\exp(\rme^{t\DC}Y)=\exp(Y+Z)=\rme^{Y}n, \hspace{.5cm}\mbox{ where }\hspace{.5cm} n:=n_{t, Y}\in N.$$
Choose neighborhoods $0\in V\subset\fh$ and $e\in U\subset H$ such that $\exp:V\to U$ is a diffeomorphism and $xU\subset xH\cap\OC^+(x)$. We prove by induction that $xU^n\subset\OC^+(x)$ for every $n\in\mathbb{N}$. The base case holds by construction. Suppose that $xU^n\subset\OC^+(x)$, and let $y\in U^{n+1}$. Write $y=gh$ with $g\in U^n$ and $h\in U$. By the induction hypothesis, there exists $\tau_0>0$ such that $xg\in\OC^+_{\tau_0}(x)$. Since $h\in U=\exp(V)$, write $h=\exp Y$ for some $Y\in V$. The preceding identity gives 
$$\varphi_{\tau_0}(h)=\varphi_{\tau_0}(\rme^Y)=\rme^Y n=hn, \hspace{.5cm}\mbox{ for some }\hspace{.5cm}n\in N.$$ 
Since $xh\in xU\subset\OC^+(x)$, $N$ is $\varphi$-invariant, and $xN\subset\OC^+(x)$ by hypothesis, there exist $\tau_1,\tau_2>0$ such that
$$xh\in\OC_{\tau_1}^+(x)\hspace{.5cm}\mbox{ and }\hspace{.5cm}x\varphi_{-\tau_0-\tau_1}(n^{-1})\in\OC^+_{\tau_2}(x).$$
Therefore, 
$$xy=xgh=xg\varphi_{\tau_0}(h)n^{-1}=xg\varphi_{\tau_0}(h)\varphi_{\tau_0+\tau_1}(\varphi_{-\tau_0-\tau_1}(n^{-1}))\in\OC_{\tau_0}^+(x)\varphi_{\tau_0}(h)\varphi_{\tau_0+\tau_1}(\varphi_{-\tau_0-\tau_1}(n^{-1})),$$
$$=\OC_{\tau_0}^+(xh)\varphi_{\tau_0+\tau_1}(\varphi_{-\tau_0-\tau_1}(n^{-1}))\subset \OC_{\tau_0+\tau_1}^+(x)\varphi_{\tau_0+\tau_1}(\varphi_{-\tau_0-\tau_1}(n^{-1}))=\OC_{\tau_0+\tau_1}^+(x\varphi_{-\tau_0-\tau_1}(n^{-1}))\subset \OC_{\tau_0+\tau_1+\tau_2}^+(x),$$
Thus $xy\in\OC^+(x)$ and $xU^{n+1}\subset\OC^+(x)$. Since $H$ is connected, it follows that $xH\subset\OC^+(x)$. This proves (iii).
\end{proof}

\subsection{Linear control systems with open reachable sets}

In this section, we show that openness of $\OC^+(x)$ implies $xG^{+,0}_1\subset\OC^+(x)$. Let us start by noticing that, since the restriction of $\varphi$ to $G^+$ is conjugated to $\rme^{t\DC|_{\fg^+}}$ and $\DC|_{\fg^+}$ has only eigenvalues with positive real parts, for any neighborhood $e\in V\subset G^+$ there exists $e\in U\subset V$ such that 
$$\varphi_t(U)\subset U, \quad \forall t\leq 0.$$
In particular, if $\OC^+(x)$ is open and $U$ is small enough, it holds that $xU\subset\OC^+(x)$ which by Proposition \ref{invariance} implies that 
$$xG^+\subset\OC^+(x).$$

The analysis of the central subgroup $G^0$ is more involved and will be carried out through a sequence of results below.

\subsubsection*{The solvable part of the central subgroup}

Our aim is to prove that, if $\mathcal{O}^+(x)$ is open and $G^0_1$ has {\bf finite semisimple center}, then $xG^0_1\subset\mathcal{O}^+(x)$. Here, having finite semisimple center means that the semisimple factor in a Levi decomposition of $G^0_1$ has finite center. We begin with the solvable case.

\begin{proposition}
\label{solvablepart}
        Let $H\subset G^0$ be a solvable connected $\varphi$-invariant subgroup. If $\OC^+(x)$ is open, then $xH\subset \OC^+(x)$.
\end{proposition}

\begin{proof}
    Since $\OC^+(x)$ is open, the intersection $xH\cap\OC^+(x)$ is a neighborhood of $x$ in $xH$. Moreover, if $\fn$ is the nilradical of $\fh$ and $N$ its associated connected subgroup, since $\DC(\fh)\subset\fh$, Proposition~\ref{invariance} implies that $xH\subset\OC^+(x)$ as soon as $xN\subset\OC^+(x)$. Therefore, we only have to prove the result for the case where $H$ is a nilpotent connected Lie group.

    Under this assumption, let $\fh$ be the Lie algebra of $H$, and consider     $$\fh=\fh_1\supset\fh_2\supset\ldots\supset\fh_p\supset\fh_{p+1}=\{0\},$$
    the lower central series of $\fh$, defined by $\fh_{i+1}=[\fh,\fh_i]$ for $i=1,\ldots,p$. Let $H_i$ denote the corresponding connected Lie subgroups.  Since $H$ is $\varphi$-invariant, $\fh$ is $\DC$-invariant, and hence $\fh_i$ is $\DC$-invariant and $H_i$ is $\varphi$-invariant for any $i=1, \ldots, p+1$. Since $\fh\subset\fg^0$, the restriction of $\DC$ to $\fh$ has only elliptic and nilpotent components, so $\DC=\DC_{\EC,\NC}$ on $\fh$. We may therefore decompose $\fh_i$ into Jordan blocks:
    $$\fh_i=\bigoplus_{k=1}^{n_i}\fh_{i, k}\hspace{.5cm}, \hspace{.5cm} i=1, \ldots, p.$$
    where the eigenvalues of $\DC_{\EC}$ on each block are of the form $\pm i\mu$ for some $\mu\in\R$. We further decompose 
    \begin{equation}
        \label{dec}
        \fh_{i, k}=\bigcup_{j\geq 0}\fh_{i, k}^j, \hspace{.5cm}\mbox{ where }\hspace{.5cm}\fh_{i, k}^j=\{Y\in \fh_{i, k}; \DC_{\NC}^jY=0\}.
    \end{equation}
    
    Since $\DC$ and $\DC_{\NC}$ commute, each subspace $\fh_{i,k}^j$ is $\DC$-invariant. We divide the proof into three steps.

{\bf Step 1:} If for any $Y\in\fh_{i, k}$ and $k=1, \ldots, n_i$, it holds that $x\exp Y\in\OC^+(x)$, then $xH_i\subset\OC^+(x)$.
\bigskip

Define the map
$$\psi:\fh_{i, 1}\times \cdots\times \fh_{i, n_i}\rightarrow H_i, \hspace{.5cm}\psi(Y_1, \ldots, Y_{n_i})=\rme^{Y_1}\cdots \rme^{Y_{n_i}}.$$
Since
$$(d\psi)_{(0, \ldots, 0)}(Y_1, \ldots, Y_{n_i})=Y_1+ \cdots+Y_{n_i},$$
$\psi$ is therefore a diffeomorphism in a neighborhood of $(0, \ldots, 0)\in \fh_{i, 1}\times \cdots\times \fh_{i, n_i}$. Since $\psi(0,\ldots,0)=e$, the identity belongs to the interior of $\operatorname{Im}(\psi)$. On the other hand, 
$$\forall t\in\R, \hspace{.5cm}\varphi_t(\psi(Y_1, \ldots, Y_{n_i}))=\varphi_t\left(\rme^{Y_1}\cdots \rme^{Y_{n_i}}\right)=\varphi_t\left(\rme^{Y_1}\right)\cdots \varphi_t\left(\rme^{Y_{n_i}}\right)$$
$$=\exp\left(\rme^{t\DC}Y_1\right)\cdots\exp\left(\rme^{t\DC}Y_{n_i}\right)=\psi\left(\rme^{t\DC}Y_1, \ldots, \rme^{t\DC}Y_{n_i}\right)\in\mathrm{Im}(\psi),$$
where the last inclusion follows from the $\DC$-invariance of each $\fh_{i,k}$. Moreover, the hypothesis that $x\exp Y\in\OC^+(x)$ for every $Y\in\fh_{i,k}$, together with the $\DC$-invariance of $\fh_{i,k}$, implies that 
$$\forall t\in\R, Y\in\fh_{i, k}, \hspace{.5cm}x\varphi_t(\exp Y)=x\exp\left(\rme^{t\DC}Y\right)\in\OC^+(x).$$
Hence, by Lemma \ref{translation},
$$x\psi(Y_1, \ldots, Y_{n_i})=x\rme^{Y_1}\cdots \rme^{Y_{n_i}}\in\OC^+(x)\rme^{Y_1}\cdots \rme^{Y_{n_i}}\subset\cdots\subset\OC^+(x)\rme^{Y_{n_i}}\subset\OC^+(x),$$
Thus, $U:=\operatorname{Im}(\psi)$ is a $\varphi$-invariant neighborhood of the identity in $H_i$ satisfying
$$xU\subset xH_i\cap\OC^+(x),$$
which by Proposition \ref{invariance} implies that $xH_i\subset\OC^+(x)$.

\bigskip
{\bf Step 2:} If $xH_{i+1}\subset \OC^+(x)$, then $xH_i\subset \OC^+(x)$.
\bigskip

By Step 1, it remains to show that $x\exp Y\in\OC^+(x)$ for all $Y\in\fh_{i, k}$, $k=1, \ldots, n_i$. Moreover, by decomposition (\ref{dec}), it is enough to show that $x\exp Y\in\OC^+(x)$ for any $Y\in\fh_{i, k}^j$ and $j\geq 0$. We prove this by induction on $j$. For $j=0$, we have $\fh_{i,k}^0=\{0\}$, and the claim follows from $x\in\OC^+(x)$. 

Assume that $x\exp Y\in\OC^+(x)$ for every $Y\in\fh_{i,k}^j$, and let $Y\in\fh_{i,k}^{j+1}$. Since $\OC^+(x)$ is open and $x\in\OC^+(x)$, there exists $m\in\N$ such that $v=\tfrac{1}{m}Y$ satisfies $x\exp v\in\OC^+(x)$. Since $\DC_{\EC}$ has a single eigenvalue on $\fh_{i,k}$, there exists $\tau_0>0$ such that $\rme^{\tau_0\DC_{\EC}}|_{\fh_{i, k}}=\id_{\fh_{i, k}}$. Now, for any $n\in\N$, we have that 
$$\rme^{n\tau_0\DC_{\NC}}v=v+n\tau_0\DC_{\NC}v+\frac{(n\tau_0)^2}{2!}\DC_{\NC}^2v+\cdots+\frac{(n\tau_0)^j}{j!}\DC_{\NC}^jv,$$
which implies that
$$v=\rme^{n\tau_0\DC_{\NC}}v+z_n,\hspace{.5cm}\mbox{ where }\hspace{.5cm} -z_n:=n\tau_0\DC_{\NC}v+\frac{(n\tau_0)^2}{2!}\DC_{\NC}^2v+\cdots+\frac{(n\tau_0)^j}{j!}\DC_{\NC}^jv\in\fh_{i,k}^j.$$
Since $H_i$ is nilpotent, the Baker--Campbell--Hausdorff formula gives 
$$\exp(\rme^{n\tau_0\DC_{\NC}}v)\exp z_n=\exp(\rme^{n\tau_0\DC_{\NC}}v+z_n+w_n)=\exp(v+w_n)$$
where $w_n$ is a sum of iterated brackets of $\rme^{n\tau_0\DC_{\NC}}v$ and $z_n$. Since $w_n\in\fh_{i+1}$, there exists $h_n\in H_{i+1}$ such that $$\exp(v+w_n)=(\exp v)h_n^{-1}.$$
Since $\rme^{n\tau_0\DC_{\EC}}v=v$, the preceding identity implies that, for every $n\in\N$,
$$\exp v=\exp(v+w_n)h_n=\exp(\rme^{n\tau_0\DC_{\NC}}v)\exp z_nh_n=\exp(\rme^{n\tau_0\DC_{\EC, \NC}}v)\exp z_nh_n$$
$$=\exp(\rme^{n\tau_0\DC}v)\exp z_nh_n=\varphi_{n\tau_0}(\exp v)\exp z_nh_n.$$
We now prove that $x\exp Y=x(\exp v)^m\in\OC^+(x)$. Since $x\exp v\in\OC^+(x)$, there exists $n_1\in\N$ with $x\exp v\in\OC^+_{n_1\tau_0}(x)$. Suppose inductively that $x(\exp v)^l\in\OC_{n_l\tau_0}^+(x)$ for some $n_l\in\N$ and let us consider $h_{n_l}$ and $z_{n_l}$ associated with $n_l$ obtained as previously, satisfying 
$$\exp v=\varphi_{n_l\tau_0}(\exp v)\exp z_{n_l}h_{n_l}.$$
The inductive hypothesis and the assumption that $xH_{i+1}\subset\OC^+(x)$, together with the $\varphi$-invariance of $H_i$ and $\exp \fh_{i, k}^i$, imply that $x\varphi_{t}(\exp z_{n_l}h_{n_l})\in\OC^+(x)$ for all $t\in\R$. Lemma~\ref{translation} therefore gives 
$$\OC^+(x)\exp z_{n_l}h_{n_l}\subset \OC^+(x).$$
Moreover,
$$x(\exp v)^l\varphi_{n_l\tau_0}(\exp v)\in \OC^+_{n_l\tau_0}(x)\varphi_{n_l\tau_0}(\exp v)=\OC^+_{n_l\tau_0}(x\exp v)\subset \OC^+_{(n_l+n_1)\tau_0}(x)\subset \OC^+(x),$$
and hence,  
$$x(\exp v)^{l+1}=x(\exp v)^l\varphi_{n_l\tau_0}(\exp v)\exp z_{n_l}h_{n_l}\in\OC^+(x)\exp z_{n_l}h_{n_l}\subset \OC^+(x),$$
which by induction implies
$$x\exp Y=x(\exp v)^m\in\OC^+(x).$$
This completes Step 2.

\bigskip
{\bf Step 3:} $xH\subset\OC^+(x)$.
\bigskip

Since $H_{p+1}=\{e\}$, we have $xH_{p+1}=\{x\}\subset\OC^+(x)$. Repeated application of Step 2 gives
$$xH_p\subset\OC^+(x)\implies xH_{p-1}\subset\OC^+(x)\implies\cdots\implies xH=xH_1\subset\OC^+(x).$$
This completes the proof.
\end{proof}
\bigskip

\subsubsection*{The semisimple part of the central subgroup}

For the semisimple case, we use the following lemma (see \cite[Lema 4.1]{SM}) to the quotient of the central subgroup by its solvable radical. 

\begin{lemma}
\label{nilpotentelement}
    Let $G$ be a semisimple Lie group with finite center and $\mathcal{S}$ a semigroup in $G$. If there is $X\in\fg$ with $\ad(X)$ nilpotent and $\rme^X\in\mathrm{int}\mathcal{S}$, then $\mathcal{S}=G$.
\end{lemma}

Let $R^0$ denote the nilradical of $G^0_1$. Since $\varphi$ restricts to a flow of automorphisms on $G_1^0$, $R^0$ is $\varphi$-invariant and hence it induces a flow of automorphisms $\hat{\varphi}$ on $L:=G^0_1/R^0$ satisfying
$$\forall t\in\R, g\in G^0 \hspace{.5cm}\pi(\varphi_t(g))=\hat{\varphi}_t(\pi(g)).$$
Since $L$ is semisimple, 
$$\forall t\in\R, \hspace{.5cm}\hat{\varphi}_t=C_{\rme^{t\hat{Z}}}, \hspace{.5cm}\mbox{ for some }\hspace{.5cm}\hat{Z}\in\fl:=\fg^0/\fr^0.$$
Therefore, if $Z\in\fg^0$ is such that $(d\pi)_eZ=\hat{Z}$, it follows that
\begin{equation}
    \label{conjugation}
    \forall t\in\R, g\in G^0, \hspace{.5cm}\varphi_t(g)=C_{\rme^{tZ}}(g)h, \hspace{.5cm}h:=h(t, g)\in R^0.
\end{equation}
For each $x\in G$, define subsets of $L$ by
$$\mathcal{S}_{t, x}:=\pi\bigl(G_1^0\cap x^{-1}\OC^+_t(x)\rme^{tZ}\bigr)\hspace{.5cm}\mbox{ and }\hspace{.5cm} \mathcal{S}_x=\bigcup_{t>0}\mathcal{S}_{t, x}.$$
Equation~(\ref{conjugation}) gives 
$$x^{-1}\phi_{t, u}(x)\rme^{tZ}=x^{-1}\phi_{t, u}(e)\varphi_t(x)\rme^{tZ}=x^{-1}\phi_{t, u}(e)\rme^{tZ}x\underbrace{\rme^{-tZ}h\rme^{tZ}}_{\in R^0},$$
it follows that 
$$\mathcal{S}_{t, x}=\pi(G_1^0\cap x^{-1}\OC^+_t(e)\rme^{tZ}x)=\pi(x)\pi\left(xG_1^0x^{-1}\cap \OC^+_t(e)\rme^{tZ}\right)\pi(x)^{-1}$$
Now, for
$x_i=\phi_{t_i, u_i}(e)\mathrm{e}^{t_iZ}$, $i=1, 2$ we have that 
$$x_1x_2=\phi_{t_1, u_1}(e)\mathrm{e}^{t_1Z}\phi_{t_2, u_2}(e)\mathrm{e}^{t_2Z}=\phi_{t_1, u_1}(e)C_{\mathrm{e}^{t_1Z}}(\phi_{t_2, u_2}(e))\mathrm{e}^{(t_1+t_2)Z}$$
$$=\phi_{t_1, u_1}(e)\varphi_{t_1}(\phi_{t_2, u_2}(e))h_1\mathrm{e}^{(t_1+t_2)Z}=\phi_{t_1, u_1}(e)\varphi_{t_1}(\phi_{t_2, u_2}(e))\mathrm{e}^{(t_1+t_2)Z}h\in\OC^+_{t_1+t_2}(e)\rme^{(t_1+t_2)Z}h,$$
where $h_1\in R^0$ is the element given by relation~(\ref{conjugation}) such that $C_{\rme^{t_1}Z}(\phi_{t_2, u_2}(e))=\varphi_{t_1}(\phi_{t_2, u_2}(e))h_1$.

Consequently, 
$$\pi\left(xG_1^0x^{-1}\cap\OC_{t_1}(e)\rme^{t_1Z}\right)\pi\left(xG_1^0x^{-1}\cap\OC_{t_2}(e)\rme^{t_2Z}\right)\subset \pi\left(xG_1^0x^{-1}\cap\OC_{t_1+t_2}(e)\rme^{(t_1+t_2)Z}\right)$$
It follows that
$$\bigcup_{t>0}\pi\left(xG_1^0x^{-1}\cap\OC_{t}(e)\rme^{tZ}\right),$$
is a semigroup. Since 
$$\mathcal{S}_x=\pi(x)\left(\bigcup_{t>0}\pi\left(xG_1^0x^{-1}\cap\OC_{t}(e)\rme^{tZ}\right)\right)\pi(x)^{-1},$$ it follows that $\mathcal{S}_x$ is a semigroup for every $x\in G$. In particular, if $\OC^+(x)$ is open, then $x\in\inner\OC_{\tau_0}^+(x)$ for some $\tau_0>0$. Consequently, 
$$G^0_1\ni\rme^{\tau_0Z}=x^{-1}x\rme^{\tau_0Z}\in x^{-1}\inner\OC_{\tau_0}(x)\rme^{\tau_0Z}\hspace{.5cm}\implies \hspace{.5cm}\rme^{\tau_0\hat{Z}}\in \inner\mathcal{S}_x.$$

We now introduce the terminology needed for the main result.

\begin{definition}
\label{finite}
    Let $G$ be a connected Lie group. We say that $G$ has finite
semisimple center if every semisimple Lie subgroup of $G$ has finite center.
\end{definition} 

\begin{remark}
    Several classes of Lie groups satisfy Definition~\ref{finite}. Examples include solvable Lie groups, semisimple Lie groups with finite center, and direct or semidirect products of groups in these classes. Moreover, Malcev's theorem and its consequences (see, for example, \cite[Theorem 4.3]{Oni}) imply that any connected Lie group with a Levi subgroup having finite center has finite semisimple center.

\end{remark}

We can now prove the main result for the central dynamical subgroup.

\begin{proposition}
\label{semisimplepart}
     If $G^0_1$ has finite semisimple center and $\OC^+(x)$ is open for some $x\in G$, then $xG^0_1\subset\OC^+(x)$. 
\end{proposition}

\begin{proof} Let $\mathcal{S}_x$ and $L$ defined as previously. For the semisimple Lie group $L$ there are two possibilities: 

\begin{itemize}
\item[1.] $L$ is a compact, semisimple Lie group: In this case, $\overline{\mathcal{S}_x}$ is a subgroup. Since $\inner\mathcal{S}_x\neq\emptyset$, we must have, by connectedness, that $\overline{\mathcal{S}_x}=\mathcal{S}_x=L$, where the equality $\mathcal{S}_x=L$ follows because $\operatorname{int}(\mathcal{S}_x^{-1})\neq\emptyset$. 

\item[2.] $L$ is a noncompact semisimple Lie group: Since $\ad(\hat{Z})$ is induced on $\fl$ by the restriction of $\DC$ to $\fg^0$, we can write $\ad(Z)=\ad(Z_{\EC})+\ad(Z_{\NC})$, with $\ad(Z_{\EC})$ skew-symmetric and $\ad(Z_{\NC})$ nilpotent. Since $G^0_1$ has semisimple finite center, $L$ has finite center, and hence $K:=\overline{\{\rme^{tZ_{\EC}}, t\in\R\}}$ is a compact subgroup \cite[Theorem 7.2]{Hel}. 

Since elements of finite order are dense in a compact group, there exists $g\in K$ such that 
$$g^n=e\hspace{.5cm}\mbox{ and }\hspace{.5cm}g\rme^{\tau_0Z_{\NC}}\in\inner\mathcal{S}_x.$$
Since $\rme^{t\hat{Z}_{\EC}}$ and $\rme^{t\hat{Z}_{\NC}}$ commute, the same holds for $g$ and $\rme^{t\hat{Z}_{\NC}}$. It follows that $$(g\rme^{\tau_0\hat{Z}_{\NC}})^n=g^n\rme^{n\tau_0\hat{Z}_{\NC}}=\rme^{n\tau_0\hat{Z}_{\NC}}\in\mathrm{int}\mathcal{S}_x,$$
 Thus, the interior of $\mathcal{S}_x$ contains an element with nilpotent adjoint action. Lemma~\ref{nilpotentelement} therefore gives 
$L=\mathcal{S}_x$.
\end{itemize}

Define $\fh:=\{X\in\fg^0: \DC X\in\fr^0\}$, and let $H$ be the connected Lie subgroup with Lie algebra $\fh$. Then $\fh$ is a $\DC$-invariant subalgebra containing $\fr^0$, and $\DC(\fh)\subset\fr^0$. Since by Proposition \ref{solvablepart} we have that $xR^0\subset\OC^+(x)$, Proposition \ref{invariance} implies that $xH\subset\OC^+(x)$. 

Equation~(\ref{conjugation}) also shows that the map 
$$ (t, s)\in\R^2\mapsto \gamma(s, t):=\rme^{-sZ}\varphi_t(\rme^{sZ})\in R^0,$$
is well-defined. Since $\gamma(0,t)=e$, we obtain 
$$\fr^0\ni \frac{\partial\gamma}{\partial s}(0, t)=(d\varphi_t)_eZ-Z=\rme^{t\DC}Z-Z\hspace{.5cm}\implies\hspace{.5cm}\frac{\partial^2\gamma}{\partial t\partial s}(0, 0)=\DC Z\in \fr^0\hspace{.5cm}\implies\hspace{.5cm} Z\in\fh,$$
and, in particular, $\rme^{tZ}R^0\subset H$ for all $t\in\R$. Since $\mathcal{S}_x=L$, 
for any $g\in G^0_1$, there exists $t>0$ such that
$$xg\in\OC_t^+(x)\rme^{tZ}R^0\subset\OC^+(x)H\subset\OC^+(x)\hspace{.5cm}\implies\hspace{.5cm}xG^0_1\subset\OC^+(x),$$
where the last inclusion follows from Lemma~\ref{translation}. This completes the proof.
\end{proof}

\subsubsection*{The main result}

If $\OC^+(x)$ is open, then $\OC^-(x)$ is open as well, and conversely. Indeed, under the LARC, $\inner\OC^-(x)$ is dense in $\OC^-(x)$, so 
$$\OC^{+}(x)\mbox{ open}\qquad\implies\qquad\inner\OC^-(x)\cap\OC^+(x)\neq\emptyset.$$
In particular, there is a periodic orbit passing through $x$ and a point of $\inner\OC^-(x)$. Since $\inner\OC^-(x)$ is negatively invariant, this orbit lies entirely in $\inner\OC^-(x)$. Hence $x\in\inner\OC^-(x)$, and $\OC^-(x)$ is open.

For the reverse-time system, whose solutions satisfy $\phi^*(t,g,u)=\phi(-t,g,u)$, we have $\OC^{+, *}(x)=\OC^-(x)$, $\DC^*=-\DC$ and 
$$(G^*)^+=G^-, \hspace{.5cm}(G^*)^0=G^0\hspace{.5cm}\mbox{ and }\hspace{.5cm}(G^*)^-=G^+,$$
Thus, the results of the preceding sections apply to the reverse-time system as well, allowing us to obtain the main result of this section. 

\begin{theorem}
    \label{mainresultcontrollability}
    Let $G$ be a connected Lie group. If $G^0_1$ has finite semisimple center and $\OC^+(x)$ is open for some $x\in G$, then 
    $$xG^{+, 0}_1\subset\OC^+(x)\hspace{.5cm}\mbox{ and }\hspace{.5cm}xG^{-, 0}_1\subset\OC^-(x).$$
\end{theorem}

\begin{proof}
    The preceding argument shows that openness of $\OC^+(x)$ implies openness of $\OC^-(x)$. Propositions~\ref{solvablepart} and~\ref{semisimplepart} then give 
    $$xG^+\cup xG_1^0\subset\OC^+(x)\hspace{.5cm}\mbox{ and }\hspace{.5cm}xG^-\cup xG_1^0\subset\OC^-(x).$$
    Since all the subgroups involved are $\varphi$-invariant, Lemma~\ref{translation} completes the proof.
\end{proof}

\begin{remark}
 If $\OC^+(x)$ is open, it contains every connected component of $xG^{+,0}$ that it intersects. To see this, let $C\subset G^{+,0}$ be a connected component and suppose that $xg\in xC\cap\OC^+(x)$. Then 
 $$xC=xgG^{+, 0}_1\subset\OC^+(x)G^{+, 0}\subset\OC^+(x),$$
 where the inclusion follows from Lemma~\ref{translation} and the preceding theorem.
\end{remark}

\section{Control sets of linear control systems}

Since $\OC^+(x)$ is open precisely when $x$ lies in the interior of a control set, we now apply the preceding results to study control sets. In particular, we show that decomposability of the group guarantees uniqueness of a control set with nonempty interior, and we describe its topological properties in terms of the dynamical subgroups.

\begin{theorem}
    Suppose that $G^0_1$ has finite semisimple center and that the system admits a control set $D$ with nonempty interior. Then the following statements hold:
\begin{enumerate}
    \item If $G$ is decomposable,  $(\inner D) G^0\subset \inner D$, $D$ is unique and $e\in\overline{D}$. Moreover, if $G=G^0$ then $D=G$.
    \item If $G=G^{+, 0}$ (resp. $G=G^{-, 0}$), then $D$ is open (resp. closed) and
    $$\forall x\in \inner D, \hspace{.5cm}\OC^+(x)=G \;\hspace{.2cm}(\mbox{resp. } \OC^-(x)=G)\hspace{.5cm}\mbox{
     and } \hspace{.5cm}\forall x\in  D, \hspace{.5cm}D=\OC^-(x) \;\hspace{.2cm}(\mbox{resp. } D=\overline{\OC^+(x)}).$$
     Conversely, if $D$ is open (resp. closed), then $G=\OC^+(x)$ (resp. $G=\OC^-(x)$) for all $x\in\inner D$;
   
     \item If $G$ is decomposable, the domain of attraction/repulsion of the unique control set $D$ satisfies
     $$\AC(D)=\bigcup_{x\in \inner D}xG^-\hspace{.5cm}\mbox{ and }\hspace{.5cm}\RC(D)=\bigcup_{x\in \inner D}xG^+.$$
     \item The subgroup $G^0$ is compact if and only if the system admits a unique bounded control set with nonempty interior.
\end{enumerate}
  
\end{theorem}
 
\begin{proof} 1. Since $G$ is decomposable, $G^0$ is connected; hence, $G$ has finite semisimple center. Theorem~\ref{mainresultcontrollability} therefore implies that openness of $\OC^+(x)$ gives
$$xG^0\subset \OC^+(x)\cap \OC^-(x).$$
Because $x\in\operatorname{int}D$ if and only if $\OC^+(x)$ is open, we have $$\inner D=\OC^+(x)\cap \OC^-(x)\hspace{.5cm}\implies\hspace{.5cm}xG^0\subset \inner D,$$
Thus, $(\inner D)G^0\subset\inner D$. 

To prove uniqueness, let $D_1$ and $D_2$ be control sets with nonempty interiors, and choose $x_i\in\operatorname{int}D_i$ for $i=1,2$. Since $G$ is decomposable, $x_1^{-1}x_2$ has a unique decomposition $x_1^{-1}x_2=g_0g_1g_2^{-1}$ with $g_0\in G^0$, $g_1\in G^+$ and $g_2\in G^-$. Set $y_1=x_1g_0$, so that $x_2g_2=y_1g_1$. Since $x_2\in\operatorname{int}D_2$, there exist $\tau_2>0$ and $u_2\in\UC$ such that $\phi_{\tau_2,u_2}(x_2)=x_2$. Hence, 
$$\phi_{n\tau_2, u_2}(x_2g_2)=\phi_{n\tau_2, u_2}(x_2)\varphi_{n\tau_2}(g_2)=x_2\varphi_{n\tau_2}(g_2)\rightarrow x_2, \hspace{.5cm}n\rightarrow+\infty.$$
Analogously, since $y_1=x_1g_0\in(\inner D)G^0\subset\inner D$, there exists $\tau_1>0$, $u_1\in\UC$ with $\phi_{-\tau_1, u_1}(y_1)=y_1$ and hence
$$\phi_{-n\tau_1, u_1}(y_1g_1)=\phi_{-n\tau_1, u_1}(y_1)\varphi_{-n\tau_1}(g_1)=y_1\varphi_{-n\tau_1}(g_1)\rightarrow y_1, \hspace{.5cm}n\rightarrow+\infty.$$
Concatenating these trajectories yields a trajectory from a point of $\inner D_1$ to a point of $\inner D_2$. Reversing the roles of the two control sets and using the decomposition of $x_1^{-1}x_2$ similarly gives a trajectory in the opposite direction. By maximality, $D_1=D_2$, proving uniqueness.   

If $G$ is decomposable, $(\inner D)G^0\subset\inner D$ implies that there exist $g_1\in G^+$ and $g_2\in G^-$ such that $x=g_1g_2\in\inner D$. If $\phi_{t,u}(x)=x$, then 
$$x=\phi_{nt, u}(x)=\phi_{nt, u}(g_1)\varphi_{nt}(g_2)\hspace{.5cm}\implies\hspace{.5cm}\phi_{nt, u}(g_1)\rightarrow x.$$
Therefore, for some $n_0\in\N$, we obtain that 
$$\phi_{n_0t, u}(g_1)\in \inner D\subset\OC^-(x)\hspace{.5cm}\implies \hspace{.5cm}g_1\in\phi_{-n_0t, u\Theta_{n_0t}u}(\OC^-(x))\subset \OC^-(x).$$
Since $\varphi_{-\tau}(g)\to e$ as $\tau\to+\infty$ and $\OC^-(x)$ is negatively invariant,
$$\forall\tau>0, \hspace{.5cm}\varphi_{-\tau}(g)\OC^-(x)\hspace{.5cm}\implies\hspace{.5cm} e\in\overline{\OC^-(x)}.$$
An analogous argument shows that $e\in\overline{\OC^+(x)}$, and therefore
$$e\in\overline{\OC^+(x)}\cap \overline{\OC^-(x)}=\overline{D},$$
This proves the claim. Finally, if $G=G^0$, then 
$$G=(\inner D)G=(\inner D)G^0\subset\inner D\subset G\hspace{.5cm}\implies\hspace{.5cm}D=G,$$
implying the assertion.
\bigskip

2. We first consider the case $G=G^{+,0}$. Then $G$ is decomposable and $D$ is unique. By Theorem~\ref{mainresultcontrollability}, for every $x\in\operatorname{int}D$, 
$$G=xG=xG^{+, 0}\subset\OC^+(x)\hspace{.5cm}\implies\hspace{.5cm}G=\OC^+(x), \hspace{.5cm}\forall x\in\inner D.$$
Moreover, since
$$D=\overline{\OC^+(x)}\cap\OC^-(x), \hspace{.5cm}x\in \inner D\hspace{.5cm}\implies\hspace{.5cm}D=\overline{\OC^+(x)}\cap\OC^-(x)=G\cap \OC^-(x)=\OC^-(x),$$
Thus, $D=\OC^-(x)$ for every $x\in\inner D$, and consequently $D$ is open.

Conversely, suppose that $D$ is open. Then 
$$\forall x\in D, \hspace{.5cm} D=\OC^-(x)\hspace{.5cm}\implies \forall x\in D, \hspace{.5cm}\OC^-(x)\subset \overline{\OC^+(x)}.$$
By Theorem~\ref{mainresultcontrollability}, 
$$xG^{-, 0}\subset \OC^-(x)\subset \overline{\OC^+(x)}\hspace{.5cm}\implies\hspace{.5cm}xG^{-, 0}G^+\subset\overline{\OC^+(x)},$$
The last inclusion uses the $\varphi$-invariance of $G^+$ and Lemma~\ref{translation}. Since $U=G^{-,0}G^+$ is a $\varphi$-invariant neighborhood of the identity contained in $\overline{\OC^+(x)}$, Proposition~\ref{invariance} gives $G=xG\subset\overline{\OC^+(x)}$. Hence $G\subset\OC^+(x)$. The assertions for the reverse-time case follow by applying the same argument to the reverse-time system.

3. Let $x\in\inner D$, and choose $\tau>0$ and $u\in\UC$ such that $\phi_{\tau,u}(x)=x$. Then, for any $g\in G^-$ we have that 
$$\phi_{n\tau, u}(xg)=\phi_{n\tau, u}(x)\varphi_{n\tau}(g)=x\varphi_{n\tau}(g).$$
Since $\varphi_{n\tau}(g)\to e$ as $n\to+\infty$, there exists $n_0\in\N$ such that 
$$\phi_{n_0\tau, u}(xg)\in\inner D\hspace{.5cm}\implies\hspace{.5cm}xg\in\AC(D)\hspace{.5cm}\implies\hspace{.5cm}xG^-\subset\AC(D)\hspace{.5cm}\implies\hspace{.5cm}\bigcup_{x\in\inner D} xG^-\subset\AC(D).$$
Analogously, we show that 
$$\bigcup_{x\in\inner D} xG^+\subset\RC(D).$$
Now let $y\in\AC(D)$. Choose $t_1>0$ and $u_1\in\UC$ such that $\phi_{t_1,u_1}(y)=z\in\inner D$. Since $G$ is decomposable, we can write $z^{-1}y=g_0g_1g_2$ with $g_0\in G^0$, $g_1\in G^+$ and $g_2\in G^-$. Choose $t_2>0$ and $u_2\in\UC$ such that $\phi_{t_2,u_2}(z)=z$. Then 
$$z=\phi_{nt_2,u_2}(z)=\phi_{nt_2,u_2}(\phi_{t_1,u_1}(y))=\phi_{nt_2,u_2}(\phi_{t_1,u_1}(zg_0g_1g_2))$$
$$=\phi_{nt_2,u_2}(\phi_{t_1,u_1}(zg_0g_1))\varphi_{nt_2+t_1}(g_2),$$
which implies that 
$$\phi_{nt_2,u_2}(\phi_{t_1,u_1}(zg_0g_1))\rightarrow z\hspace{.5cm}\implies\hspace{.5cm}zg_0g_1\in\AC(D).$$
On the other hand, since $(\inner D)G^0\subset\inner D$, we have $zg_0\in\inner D$. Hence,  
$$zg_0g_1\in zg_0G^+\subset\bigcup_{x\in\inner D}xG^+\subset \RC(D)\hspace{.5cm}\implies\hspace{.5cm} x:=zg_0g_1\in \AC(D)\cap\RC(D)=\inner D.$$
Therefore,
$$y=zg_0g_1g_2=xg_2\in xG^-\subset \bigcup_{x\in\inner D}xG^-,$$
This proves one inclusion. The reverse inclusion follows by the analogous argument for the repulsion domain and is given by
$$\RC(D)\subset \bigcup_{x\in\inner D}xG^+,$$
This completes the proof.

\bigskip

4. By \cite[Proposition 3.3]{DSAyGZ}, compactness of $G^0$ implies that $G$ is decomposable, so the first item gives uniqueness of $D$. Moreover, \cite[Theorem 3.7]{DS2} yields a unique compact chain control set under this assumption. Since every control set with nonempty interior is contained in a chain control set \cite[Corollary 4.3.12]{FCWK}, $D$ is bounded. Conversely, suppose that the system admits a bounded control set $D$. By Theorem~\ref{mainresultcontrollability}, 
$$\forall x\in \inner D, \hspace{.5cm}xG^0\subset \OC^+(x)\cap \OC^-(x)=\inner D\hspace{.5cm}\implies\hspace{.5cm} G^0\mbox{ is a compact subgroup},$$
This completes the proof.
\end{proof}

\section{Conclusions and future work}

The results of this paper describe how the dynamical subgroups associated with the drift govern the structure of control sets with nonempty interior. Under the assumption that the identity component of the central dynamical subgroup has finite semisimple center, we show that openness of the positive reachable set at a point $x\in G$ forces the corresponding translates of the positive and negative dynamical subgroups to lie in the positive and negative reachable sets, respectively. In particular, when the group is decomposable, the existence of a control set with nonempty interior implies its uniqueness, and its domains of attraction and repulsion can be described in terms of $G^-$ and $G^+$. We also relate the existence of a unique bounded control set with nonempty interior to compactness of the central dynamical subgroup.

These conclusions are conditional on the existence of a control set with nonempty interior. Thus, a natural problem for further research is to find weak and verifiable hypotheses that guarantee such existence. In the present setting, this is closely related to identifying assumptions on the system that ensure the positive reachable set is open at some point of $G$, without requiring openness at the identity. Such criteria would complement the structural results proved here and broaden their applicability.

Some progress toward this existence problem has been made for solvable and nilpotent Lie groups. For nilpotent Lie groups, Da Silva \cite{DaSilvaRojasNilpotent} proves that the Lie algebra rank condition, together with compactness of the nilpotent part of the generalized kernel of the drift, guarantees the existence of a control set with nonempty interior; the control set is unique, and the generalized kernel is contained in its closure. This result is extended for solvable Lie groups in ~\cite{DaSilvaSolvable} showing that, at least for solvable Lie groups, some control on the nilpotent part of the drift that remains in the nilradical have to be controlled. These results are consistent with \cite[Example 4.1]{DaSilvaRojasNilpotent}, which shows that the Lie algebra rank condition (LARC) is not sufficient to guarantee controllability for a linear control system on the Heisenberg group when the associated derivation is nilpotent.

A first direction is therefore to determine whether comparable existence criteria can be established for broader classes of Lie groups, in particular for groups whose central dynamical subgroup has finite semisimple center. More generally, it remains to understand which properties of the drift and its dynamical subgroups can replace the compactness assumptions used in the solvable and nilpotent cases. Establishing such criteria would provide a more complete picture by combining the structural description of control sets developed here with general conditions guaranteeing that these sets exist.

\section{Funding declaration}

This research was partially supported by UTA research project Fortalecimientos Grupos de Investigación Código
8802-25 and by ANID - Chile through Fondecyt Regular 1260064 (A. Da Silva)

\end{document}